\documentclass[12pt]{amsart}
\usepackage{amsmath}
\usepackage{amssymb}
\usepackage{amsfonts}
\usepackage{mathrsfs}
\usepackage{graphicx}
\usepackage{epsfig}
\usepackage[T1]{fontenc}
\numberwithin{equation}{section}       % Number formulas within sections

\theoremstyle{plain}
\newtheorem{theorem}{Theorem}[section]

\newtheorem{prop}{Proposition}[section]

\newtheorem{coro}[prop]{Corollary}
\newtheorem{lemma}[prop]{Lemma}

\newtheorem{definition}[prop]{Definition}

\newtheorem{remark}[prop]{Remark}
\newtheorem{exam}[prop]{Example}

\newtheoremstyle{citing}% name
  {3pt}%      Space above, empty = `usual value'
  {3pt}%      Space below
  {\itshape}% Body font
  {}%         Indent amount (empty = no indent, \parindent = para indent)
  {\bfseries}% Thm head font
  {.}%        Punctuation after thm head
  {.5em}%     Space after thm head: " " = normal interword space;
  {\thmnote{#3}}% Thm head spec

\theoremstyle{citing}
\DeclareMathAlphabet{\mathpzc}{OT1}{pzc}{m}{it} % Zapf Chancery math alphabet

\newcommand{\C}{\mathbb{C}}

\newcommand{\N}{\mathbb{N}}

\newcommand{\teta}{\widetilde{\teta}}

\newcommand{\eps}{\varepsilon}
\DeclareMathOperator{\supp}{supp} % Support of a measure
\begin{document}

\title[]{Polynomial-like dynamics of analytic maps II: meromorphic invariant line fields}
%Analytic proper maps over a completely invariant compact set}
%{On the dynamics of analytic maps of the completely invariant compact}
%{Completely invariant compacts of analytic maps}
%Holomorphic maps with the completely invariant compact}

\author{Genadi Levin}

\address{Institute of Mathematics, The Hebrew University of Jerusalem, Givat Ram,
Jerusalem, 91904, Israel}

\email{levin@math.huji.ac.il}

\date{\today}

\maketitle

\begin{abstract}

In \cite{bi}, we introduce and study backward invariant (BI) maps and show that a BI map $g$ has a polynomial-like (PL) restriction around its postcritical $P_g$ set if and only if it admits a completely invariant compact $K\supset P_g$. Here, we apply this to prove that if a BI map
admits a meromorphic fully invariant line field outside of a forward invariant compact, then either it has a PL restriction around its postcritical set or it is a Chebyshev-like map.
\end{abstract}

%\tableofcontents

\section{Introduction and main results}

\subsection{BI maps}\label{ss-bi}
We begin with reminding main definitions, results as well as some examples of \cite{bi}.
Let
\begin{equation}\label{d-proper}
g:U_{-1}\to U_0
\end{equation}
be a proper holomorphic map
of some degree $d\ge 2$, where $U_{-1}, U_0$ are Jordan domains. Let
$$C_g:=\{z\in U_{-1}: g'(z)=0\}$$
be the (non-empty) set
of critical points of the map (\ref{d-proper}).
\begin{definition}\label{d-bi}
The map (\ref{d-proper}) is called backward invariant (BI map) if
there exist a sequence
$$U_0, U_{-1},...,U_{-n},...$$
of Jordan domains and a holomorphic extension
$g:\cup_{i=1}^\infty U_{-i}\to \cup_{i=0}^\infty U_{-i}$ of $g: U_{-1}\to U_0$ such that
the following hold, for every $i=0,1,...$:
\begin{itemize}
\item $g(U_{-i-1})=U_{-i}$ and $g:U_{-i-1}\to U_{-i}$ is a proper map of degree $d$,
\item
the critical set
$C_g\subset U_{-i-1}$
%$P_g$ is well-defined,
and the postcritical set
$$P_g=\overline{\cup_{n>0} g^n(C_g)}\subset U_{-i}.$$
Moreover, we assume that if $P_g$ is a singleton $\{c\}$ then $g^{-1}(c)\neq \{c\}$.
\end{itemize}
\end{definition}
In the sequel, $U'=\cup_{i=1}^\infty U_{-i}$, $U=\cup_{i=0}^\infty U_{-i}$ so that, slightly abusing notation,
\begin{equation}\label{eq-bi}
g: \cup_{i=1}^\infty U_{-i}\to \cup_{i=0}^\infty U_{-i}, \mbox{ or simply } g: U'\to U,
%\mbox{ where } U'=\cup_{i=1}^\infty U_{-i}, U=\cup_{i=0}^\infty U_{-i},
\end{equation}
always refer to the BI map (unless stated otherwise).

We call a BI-map {\it trivial} if
there exists an attracting fixed point $a\in \cap_{i\ge 0} U_{-i}$ such that
$g^n(z)\to a$ for all $z\in \cup_{i\ge 0} U_{-i}$.
Throughout the paper, we assume that all BI maps are {\it not trivial}, unless stated otherwise.

For every $i\ge 0$ and $n\ge 1$, the map $g^n: U_{-i-n}\to U_{-i}$ is a proper map of degree $d^n$.
By $g_i^{-n}: U_{-i}\to U_{-i-n}$ we denote the inverse (multi-valued) map.
%Given $A\subset U_{-i}$, $g_i^{-n}(A)=\{y\in U_{-i-n}: g^n(y)\in A\}$.

Recall that a {\it polynomial-like (PL)} map is a triple $(V', V, g)$ where $V', V$ are topological disks in the plane
%(i.e., simply connected bounded domains in the plane)
such that
$\overline{V'}\subset V$ and $g: V'\to V$ is a proper holomorphic map of some degree $d\ge 2$ \cite{DH}.
The non-escaping set $K_g:=\{z: g^n(z)\in U_{-1}, n=0,1,2,...\}$
%=\cap_{i>0} U_{-i}$
is called the {\it filled Julia set} of the PL map $g$.
It is easy to see that $K_g$ is a {\it compact} set, it is {\it full},
i.e., its complement $\C\setminus K_g$ is connected,
and is {\it completely invariant}, i.e., $g^{-1}(K_g)=K_g$.
The compact $K_g$ is connected if and only if $C_g\subset K_g$ where $C_g=\{z\in V': g'(z)=0\}$. Equivalently, $P_g\subset V'$.

The Straightening Theorem of Douady and Hubbard \cite{DH} says that a PL map $g: V'\to V$ is hybrid equivalent (i.e.,
conjugate in some neighborhood of $K_g$ by a quasiconformal homeomorphism which is conformal a.e. on $K_g$) to
a polynomial of degree $d$.
%Since the polynomial dynamics is well-understood, see e.g., \cite{CG}, this gives a complete description of the dynamics on $K_g$. In particular, the set of repelling periodic points of the map $g: K_g\to K_g$ is dense in $\partial K_g$, for every $n\in\N$, the map $g^n:K_g\to K_g$ has $d^n$ fixed points (counting multiplicity), every component of the interior of $K_g$ is (pre)periodic \cite{Su}, etc. Moreover, the set of limit points of $\{g^{-n}(x)\}_{n\ge 0}$ coincide with $\partial K_g$, for all $x\in K_g$ with the only exception if $g^{-1}(x)=\{x\}$ (in the latter case, $C_g=\{x\}$ and is completely invariant).

%A nice feature of a PL map $g: V'\to V$ (which will be used at the end of the paper) is its stability: a small perturbation $(\tilde V, \tilde g)$ of the pair $(V, g)$ is again a PL map $\tilde g: \tilde g^{-1}(\tilde V)\to \tilde V$.

Every PL map is, essentially, a BI map:
\begin{exam}\label{ex-1}
Given a PL map $g: V'\to V$ with connected $K_g$,
choose any Jordan domain $U_0\subset V$ such that $K_g\subset U_0$ and let $U_{-i}:=g^{-i}(U_0)$, $i=0,1,2,...$.
%such that $P_g\subset U_0$ and $\partial U_0$ is close enough to $\partial V$
%which is slightly smaller than $V$ (if $V$ is Jordan itself, one can take $U_0=V$). Then $U_{-i}:=g^{-i}(U_0)$, $i=0,1,2,...$, is a well-defined (decreasing in this case) sequence of Jordan domains such that $P_g\subset U_{-i}$ and $g: U_{-i-1}\to U_{-i}$
%is proper degree $d$, for each $i$. 
Assume additionally that $C_g$ is not a completely invariant singleton
(equivalently, $g: V'\to V$ is not hybrid equivalent to the power map $z\mapsto z^{\deg g}$).
Then $g:\cup_{i\ge 1}U_{-i}\to \cup_{i\ge 0}U_{-i}$ is a BI map.
\end{exam}

%See Section \ref{ss-exa} for examples of BI maps which are not polynomial-like.

%Example \ref{ex-1} makes natural the following

\begin{definition}\label{d-bi-pl}
The BI map $g: U'\to U$ has a polynomial-like restriction (around $P_g$) if
there exists a topological disk $V\subset U_0$ as follows: if $V':=g_0^{-1}(V)$ then
$P_g\subset V'\subset\overline{V'}\subset V$
%, such that $V':=g^{-1}(V)$ is compactly contained in $V$
and
$g:V'\to V$ is a polynomial-like map of degree $d$.
\end{definition}
In this case, the filled Julia set $K$ of the PL map $g:V'\to V$ is a full completely invariant compact containing $P_g$.

%\subsection{Main result}

Example \ref{ex-1} provides us a necessary condition for a BI map to have a PL restriction: the existence of a full completely invariant compact set that contains all critical points. In \cite{bi}, it is proved that this necessary condition is also sufficient:
\begin{theorem}\label{thm-m}
Suppose that $g: U_{-1}\to U_0$ is a proper holomorphic map of some degree $d\ge 2$
which extends to a BI map $g: U_{-i-1}\to U_{-i}$, $i=1,2,...$.
Let $K\subset \cap_{i\ge 0} U_{-i}$ be a compact set as follows:
\begin{enumerate}
\item [(t1)] $K$ is completely invariant,
%i.e., $K\subset U_{-1}\cap U_0$ is a completely invariant compact set, i.e.,
%$$g^{-1}(K)=K,$$
\item [(t2)] $K$ is a full compact and $P_g\subset K$.
\end{enumerate}
Then $g$ has a polynomial-like restriction
and $K$ is its filled Julia set. In particular, $K$ is a continuum,
%Equivalently, $K$ is connected and $g: U_{-1}\to U_0$ is hybrid equivalent in a neighborhood of $K$ to a unique (up to linear change of coordinates) polynomial of degree $d$.
%, periodic points of $g: U_{-1}\to U_0$
%all lie in $K$ and are dense in $\partial K$, and, for every $n\in\N$,
%the number of fixed point of $g^n:K\to K$ is equal to $d^n$ (counting multiplicities).
%that is, $K$ has to be connected and there exist simply-connected domains $U, V$ such that $\overline{U}\subset V$ and
%$g:U\to V$ is a proper map of degree $d$ and
%$K=\{z: g^n(z)\in U, n=0,1,...\}$.
\end{theorem}

%\subsection{Results}\label{ss-mainres}

\subsection{Holomorphic/meromorphic invariant line fields of BI maps: Theorem \ref{thm-hol-lf}}\label{sss-hol}
%Motivated by \cite{L-ilf} and by Example \ref{ex-3}, we derive the following corollary of Theorem \ref{thm-m}.
The main result of the present paper is the following Theorem \ref{thm-hol-lf}. It was motivated by
%\cite{L-ilf} and, first of all, by
\cite{mcm}
%and, in turn,
which inspired the first part \cite{bi} as well, see Example 2.3 and Section 8 of \cite{bi}, and \cite{bi-iii} for more details and some applications of BI maps and Theorem \ref{thm-hol-lf}.
% of our study including Theorem \ref{thm-m}.

Recall that a {\it line field} is a Beltrami differential $\mu d\bar z/dz$ with $|\mu|=1$ on a set $A$ of positive measure
and $\mu=0$ elsewhere. If $\Psi: E'\to E$ is a holomorphic map, a line field $\mu$ supported on $A\subset E'\cup E$ is said to be $\Psi$-invariant
if
$$\Psi^*\mu:=(\overline{\Psi'}/\Psi') \mu\circ \Psi=\mu$$
whenever $\Psi'\neq 0$.
and both sides are well-defined.
A line field $\mu d\bar z/dz$
is {\it holomorphic/meromorphic} on an open set $\Omega$ if locally
$\mu=|\phi|/\phi$ where $\phi$ is holomorphic/meromorphic.
It is easy to check that such $\phi$ is uniquely defined up to a multiplicative positive constant. Hence, the following definition makes sense:
we say that a holomorphic/meromorphic line field $\mu$ has {\it zero/pole} at $z_0$ of order $m\ge 1$ if $z_0$ is a zero/pole of $\phi$ of order $m$, and $\mu$ is {\it locally univalent} if $\phi(z_0)\neq 0$ (equivalently, $\mu d\bar z/dz=h^*(d\bar z/dz)$ where $h(z)=\int_{z_0}^z\phi$ is locally univalent).

%If $\Psi: E'\to E$ is a holomorphic map, a line field $\mu$ supported on $A\subset E'\cup E$ is said to be $\Psi$-invariant
%if $\Psi^*\mu:=(\overline{\Psi'}/\Psi') \mu\circ \Psi=\mu$ whenever $\Psi'\neq 0$.
%and both sides are well-defined.

%\begin{definition}\label{d-inv-lf}
%Let $g:U'\to U$ be a BI map and $K\subset\cap_{i\ge 0} U_{-i}$ be a completely invariant full compact set (where $K=\emptyset$
%or $C_g\setminus K\neq\emptyset$ are not excluded). Then any holomorphic/meromorphic line field $\mu$ which is supported on $U\setminus K$, invariant by $g$ and locally univalent near $\partial U_0$ is called a meromorphic invariant line field of $g$.
%\end{definition}

If $Y\subset\C$ is a compact, let $\hat Y$, the topological hull of $Y$, be the complement to the unbounded component
of $\C\setminus Y$.

%Then $\hat X$ is a full compact and each component of the interior $Int(\hat X)$ is a simply connected domain.
%The latter implies that if $X\subset U_{-i}$ then $\hat X\subset U_{-i}$ as well.

%$$GO(x)=\{z: g^m(z)=g^n(x)\mbox{ for some } m,n\ge 0\mbox{ whenever } g^n(x)\mbox{ is well-defined }\}.$$

Notice that in the next statement the line field is defined initially outside of an invariant compact.
\begin{theorem}\label{thm-hol-lf}
Let $g:U'\to U$ be a BI map of degree $d\ge 2$ and $P_g\subset X\subset\cap_{i\ge0}U_{-i}$ where $X$ is a forward invariant compact set, i.e., $g(X)\subset X$.
Suppose that $\Lambda$ is a locally univalent line field on $D_\infty:=U\setminus \hat X$ which is $g$-invariant.
Moreover, assume that $\Lambda$ is invariant by the full dynamics generated by $g: U'\to U$, that is,
for any $m,n\ge 0$ and any branch $F$ of $g^{-m}\circ g^n$ which is well-defined and univalent in some
open set $W\subset U\setminus \hat X$ such that $F(W)\subset U\setminus \hat X$, we have:
$$F^*\Lambda=\Lambda.$$
Then one of the following (PL)-(CH) holds:

(PL) let $K=\hat X$ be the topological hull of $X$. Then:

(i) $K\subset \cap_{i\ge0}U_{-i}$ and is completely invariant, i.e., $g^{-1}(K)=K$,
%there exists a completely invariant full compact set $K$ such that $P_g\subset K\subset\hat X$,

(ii) there exists
a polynomial-like restriction $g: V'\to V$ of degree $d$, where $V', V$ with $\overline{V'}\subset V$
are simply connected neighborhoods of $K$ and $K$ is the filled Julia set of the PL map $g: V'\to V$, and

(iii) $\Lambda$ extends to a holomorphic locally univalent line field on $U\setminus K$ which is $g$-invariant.
%In fact, $K=\hat X$.

(Ch) $g: U'\to U$ is a Chebyshev-like map meaning the following.

1. Let $PO_g=\cup_{n\ge 1}g^n(C_g)$. Then $PO_g$ is a finite set, i.e. each critical point $c\in C_g$ is eventually periodic.

2. No forward iterate of a critical point of $g$ is a critical point.

3. Each critical point of $g$ is simple.

4. The multiplier of each periodic
%orbit in $PO_g$
point of $g:U'\to U$ is real.

5. $g^{-1}(PO_g)=PO_g\cup C_g$.

Moreover, $\Lambda$ extends to a meromorphic invariant line field
%$\Lambda_*$
on the entire $U$, which is
%$\Lambda_*$ is
holomorphic locally univalent on $U\setminus PO_g$
and has a simple pole at every point of $PO_g$.
%$g$ is a Chebyshev-like map of degree $d=2$, i.e., $g''(c)\neq 0$ and $P_g=\{g(c), g^2(c)\}$ (that is, $g^3(c)=g^2(c)$).
%    Moreover, $\Lambda_*$ is a meromorphic invariant line field in $U$ which is holomorphic locally univalent on $U\setminus \{g(c), g^2(c)\}$
%and has simple poles at $g(c), g^2(c)$.
\end{theorem}

\begin{remark}\label{r-inv-lf}
%1. By Lemma \ref{l-inv-X}, the topological hull $\hat X$ of $X$ is forward invariant too.
%, so that $g^{-1}(D_\infty)\subset D_\infty$. 2.
In the course of the proof, $K$ is defined as the maximal completely invariant subset of $\hat X$.
By Proposition \ref{p-inv}, such $K$ is full, i.e., $K=\hat K$.
%It is natural to compare conditions and conclusions of Theorems \ref{thm-m} and \ref{thm-hol-lf}.
If $K\neq\emptyset$ and $P_g\subset K$, then the existence of the PL restriction follows immediately from Theorem \ref{thm-m}.
The core of the proof of Theorem \ref{thm-hol-lf} is to show that if $K\neq\emptyset$, then simply the presence of the line field $\Lambda$ as above rules out the
possibility that $P_g\setminus K\neq\emptyset$.

\end{remark}

\begin{remark} Concerning the alternative
%(b2),
(Ch), as soon as we know that $\Lambda$ extends to an invariant meromorphic line field to the whole $U$, the rest of
%(b2)
(Ch)
%and its proof repeat
follows essentially the proof of Proposition 13.2 of \cite{box}, or can be derived from Lemma \ref{l-loc-inv-lf}.
\end{remark}

\begin{remark}\label{r-cheb}

The alternative
%(b2)
(Ch) happens. Indeed, let $f(z)=z^2-2$ be the Chebyshev quadratic polynomial so that
$P_f=\{-2, 2\}$ and its Julia set is $[-2,2]$. Take any Jordan domain $U_0$ which contains points $\pm 2$
and define $U_{-i}=f^{-i}(U_0)$, $i=1,2,...$. Then the collection $\{g=f|_{U_{-i-1}}: U_{-i-1}\to U_{-i}\}_{i\ge 0}$ is a BI map
which has no a PL restriction whenever $[-2,2]\not\subset U_0$. On the other hand, the quadratic differential $dz^2/(z^2-4)$ is holomorphic locally univalent and invariant in $\cup_{i\ge 0} U_{-i}\setminus \{\pm 2\}$
and obviously satisfies (Ch).
%(b2).
%The next claim shows that, in the unicritical case, it is essentially the only possibility for (b2) to hold.
\end{remark}
We have the following
\begin{coro}\label{co-m}
Let $g: W'\to W$ be a proper holomorphic map of some degree $d\ge 2$, where $W'\subset W\subset\C$ are simply connected domains and $W'\neq W$.
Assume that there exists a compact $X$ and a line field $\Lambda$ as follows: $P_g\subset X\subset W'$, $g(X)\subset X$,
$\supp(\Lambda)=W\setminus \hat X$ and $\Lambda$ is locally univalent. Assume that $\Lambda$ is $g$-invariant and, moreover, fully $g$-invariant, (see Theorem \ref{thm-hol-lf}). Then either (PL) or (Ch) of Theorem \ref{thm-hol-lf} holds, i.e., either $g: W'\to W$ admits a PL restriction around $P_g$ and $\Lambda$ extends to a $g$-invariant locally univalent line field to the complement $W\setminus K_g$ of its filled Julia set $K_g$, or $g$ is Chebyshev-like and $\Lambda$ extends to a meromorphic $g$-invariant line field to the whole $W$ with (simple) poles at the points of $PO_g$.
\end{coro}
\begin{proof} Choose a Jordan domain $U_0\subset W$ such that $X\subset U_0$ and let $U_{-i}=g^{-i}(U_0)$, $i=0,1,...$.
Then $g: \cup_{i>0}U_{-i}\to\cup_{i\ge 0}U_{-i}$ is a BI map and Theorem \ref{thm-hol-lf} applies.
\end{proof}

{\bf AI declaration.} No AI tools were used during preparation and writing of this preprint.

\section{On BI maps}\label{s-bi}

\subsection{Three possibilities for BI map}\label{ss-alt}
The following is proved in \cite{bi}.
Let $g: U'\to U$ be a BI map, where $U'=\cup_{i=1}^\infty U_{-i}$, $U=\cup_{i=0}^\infty U_{-i}$.
Let us fix a Jordan curve $\Gamma_0$ in $U_0$ which encloses the postcritical set $P_g$.
%For example, any Jordan curve which is close to $\partial U_0$ is like this.
Let $V_0$ be the Jordan domain bounded by $\Gamma_0$, so that $\overline{V_0}\subset U_0$.

Let $g: U'\to U$ be a BI map, where $U'=\cup_{i=1}^\infty U_{-i}$, $U=\cup_{i=0}^\infty U_{-i}$.
Let us fix a Jordan curve $\Gamma_0$ in $U_0$ which encloses the postcritical set $P_g$.
%For example, any Jordan curve which is close to $\partial U_0$ is like this.
Let $V_0$ be the Jordan domain bounded by $\Gamma_0$, so that $\overline{V_0}\subset U_0$.
Let, for each $n>0$, $V_{-n}=g_0^{-n}(V_0)$ (which is compactly contained in $U_{-n}$) and $\Gamma_{n}=\partial V_{-n}$
(which is a Jordan curve).
A priori, there are $3$ possibilities:

(A) $\Gamma_n\cap\Gamma_0\neq\emptyset$ for all $n$.

(B) For some $n>0$, $\overline V_{-n}\subset V_0$.

(C) For some $n>0$, $\overline V_0\subset V_{-n}$.
\begin{prop}\label{p-bi}
Assume that (A) holds. Then, for every $\eps>0$ and every $n$ big enough, the map $g^n: U_{-n}\to U_0$ has a repelling fixed point
in $\eps$-neighborhood of $\Gamma_0$.

Assume that (B) holds. Then $g^n: V_{-n}\to V_0$ is a PL map of degree $d^n$. Assume additionally that
there is a full compact $K\subset \cap_{i\ge 0}U_{-i}$
such that $g^{-1}(K)=K$ and $K\subset V_0$.
Then $P_g\subset K$ and there exist a polynomial-like restriction
$g: V'\to V$ where $V$ is a simply connected neighborhood of $K$ and $K$ is the filled Julia set of $g: V'\to V$.

Assume (C) holds.
Then
%the restricted BI map $g: V'\to V$ where $V'=\cup_{i\ge 1}g^{-i}(V_0)$, $V=\cup_{i\ge 0}g^{-i}(V_0)$ is trivial:
there is an attracting fixed point
$a\in \cap_{i\ge 0}g^{-i}(V_0)$ such that
$g^n(z)\to a$ for all $z\in \cup_{i\ge 0}g^{-i}(V_0)$.
%periodic orbit $O$ such that $g^j(z)\to O$ for all $z\in U_0$.
Moreover, $g$ has no a completely invariant compact.
Finally, if the alternative (C) holds for a sequence of $\Gamma_0$'s that tends to $\partial U$, then the BI map $g: U'\to U$ is trivial: there is an attracting fixed point $a\in \cap_{i\ge 0} U_{-i}$ such that
$g^n(z)\to a$ for all $z\in U$.
%periodic orbit $O$ such that $g^j(z)\to O$ for all $z\in U_0$.
%Moreover, it has no a completely invariant compact.
%If, additionally, there exists a completely invariant compact $K$ then $C_g$ is a single point $c$ and $K=\{a\}=\{c\}$.
\end{prop}

\subsection{A complement to and a
generalization of Theorem \ref{thm-m}}\label{ss-gen}

%{\it A complement.}
%For an application of Theorem \ref{thm-hol-lf}, we need the following complement to Theorem \ref{thm-m}:
\begin{prop}\label{p-compl}
Under the conditions of Theorem \ref{thm-m}, let $g:V'\to V$ be a PL restriction around $P_g$ with the filled Julia set $K$.
Then for every Jordan domain $L$ such that $K\subset L\subset\subset U_0$ there exists $N>0$ such that
$\overline{g_0^{-N}(L)}\subset V'$.
\end{prop}
\begin{proof} Apply Proposition \ref{p-bi} to the Jordan curve $\Gamma_0=\partial L$. By Theorem 1.2 of \cite{bi}, the alternative (B) of Proposition \ref{p-bi} must hold: there exists $n>0$ such that $G:=g^n: L_{-n}\to L$ is a PL map with the filled Julia set $K$, where
\begin{equation}\label{eq-compl}
L_{-n}=g_0^{-n}(L) \mbox{ and } L_n\subset\subset L.
\end{equation}
By (\ref{eq-compl}), one can define $L_{-nj}:=G^{-j}(L)$, $j=1,2,...,$ and this is a decreasing sequence of Jordan domains shrinking to $K$. We have, for every $j$: $G^j: L_{-nj}\to L$ is proper. As $\overline{L}\subset U_0$, then (\ref{eq-compl}) implies that $G^j=g^{nj}$. Thus
\begin{equation}\label{eq-pro1}
g^{nj}: L_{-nj}\to L
\end{equation}
is a proper map where $K\subset L_{-nj}$. On the other hand,
let $\Omega_{-nj}=g_0^{-nj}(L)$. Then
\begin{equation}\label{eq-pro2}
g^{nj}:\Omega_{-nj}\to L
\end{equation}
is another proper map. Observe that, because $K$ is completely invariant,
$K\subset \Omega_{-nj}$ as well.
As (\ref{eq-pro1})-(\ref{eq-pro2}) are both proper, there necessary $g^{nj}(\partial L_{-nj})=\partial L=g^{nj}(\partial\Omega_{-nj})$.
Since $K\subset L_{-nj}\cap \Omega_{-nj}$, this implies that $L_{-nj}=\Omega_{-nj}$. It remains to choose $N=nj>0$ so that
$\overline{L_{-nj}}\subset V'$.
\end{proof}

For the proof of Theorem \ref{thm-hol-lf} we need a slight generalization of Theorem \ref{thm-m}.
Note that without the condition (t2) of Theorem \ref{thm-m}, i.e., assuming only (t1)
the proof of Theorem \ref{thm-m} in \cite{bi} partly breaks down. However, it still works under the following slightly weaker assumption than (t2).
First, note that in view of (t1), the condition
(t2) is equivalent to the following: $C_g\subset K$.
Let $C'_g:=C_g\setminus K$ and $P_g':=\overline{\{g^i(c): c\in C_g', i>0\}}$.
\begin{theorem}\label{thm-m-compl}
Let $g: \cup_{i\ge 1}U_{-i}\to \cup_{i\ge 0}U_0$ be a BI map,
%is a proper holomorphic map of some degree $d\ge 2$
%which extends to a BI map $g: U_{-i-1}\to U_{-i}$, $i=1,2,...$.
$K\subset \cap_{i\ge 0} U_{-i}$ a full compact and $g^{-1}(K)=K$.
%Assume that $g$ has no a PL restriction around $P_g$.
Then: (a) either $P_g\subset K$ and $g$ has a PL restriction around $P_g$, (b) or
$C'_g\neq\emptyset$ and either
$P_g'$ intersects (the boundary of) $K$  or $P_g'$ separates some point of $K$ and $\infty$;
in particular, the set $P'_g$ has to be infinite.
\end{theorem}
\begin{proof}
Assume that neither (a) nor (b) hold, i.e., $C'_g\neq\emptyset$, $P'_g\cap K=\emptyset$ and no point of $K$ is separated by $P'_g$
from $\infty$.
First, let $K$ be connected. Conditions on $P_g$ imply that there exists a topological disk $W\supset K$ such that $W\cap P'_g=\emptyset$.
As $g^{-1}(K)=K$ and $K$ is a non-trivial continuum, there exists a simply-connected component $W'$ of $g^{-1}(W)$ containing $K$.
As $g:K\to K$ has degree $d$, this imply that $W$ contains $g(C_g)\supset g(C'_g)$, i.e., $W\cap P'_g\neq\emptyset$, a contradiction.
Let $K$ be disconnected.  Then the proof of Theorem \ref{thm-m} for disconnected $K$, see Sect. 4.2 of \cite{bi}, holds word by word,
with precisely two minor changes as follows (using notations as in Sect 4.2 of \cite{bi}: (1) we choose Jordan domains $Q_i$ so that $\overline{Q_i}\cap P'_g=\emptyset$, $i=1,...,m$,
which is possible because $P'_g\cap K=\emptyset$, (2) the arc $\alpha$ is such that $\alpha\cap P'_g=\emptyset$, which is possible because
$P'_g$ cannot separate the point $a$ and points of $K$ as otherwise $P_g'$ would separate a point of $K$ and $\infty$.
\end{proof}

%Note that (t1) implies $g^{-1}(\partial K)=\partial K$, and the same for the interior of $K$.

%Note that {\it a priori} $K$ does not have to be connected although {\it a posteriori} it is.

\subsection{Completely invariant compacts inside of forward invariant compacts}\label{ss-compl}
We start with a general fact:
\begin{lemma}\label{l-inv-X}
Let $g:U_{-1}\to U_0$ be a proper holomorphic map between topological disks.
Assume that $P_g:=\overline{\cup_{k>0}g^k(C_g)}$ is well-defined and is a subset of $U$.
Let $X\subset U_{-1}\cap U_0$ be a compact set such that $P_g\cup C_g\subset X$ and $g(X)\subset X$. Then:

(i)$\hat X\subset U_{-1}\cap U_0$ and $g^{-1}(U_0\setminus \hat X)\subset U_{-1}\setminus \hat X$,

(ii) $g(\hat X)\subset \hat X$.

\end{lemma}

\begin{proof}
(i) $\hat X\subset U_{-1}\cap U_0$ because $U_{-1},U_0$ are simply-connected.
As $U_0\setminus \hat X$ is a connected open set,
one can join any $z\in U_0\setminus \hat X$ with $\partial U_0$ by a simple curve $\gamma$ in $U_0\setminus \hat X$. Let $\gamma'$ be a component of $g^{-1}(\gamma)$. It is also a simple curve. If $\gamma'$ crossed $\partial \hat X$ then $\gamma$ would contain a point of $\hat X$ because $g(\partial\hat X)\subset g(X)\subset X\subset \hat X$, a contradiction. Therefore, $\gamma'\subset U_{-1}\setminus \hat X$.
This proves (i).
(ii) follows from (i).
\end{proof}

Now, let $g: U'\to U$ be a BI map and $X\subset\cap_{i\ge 0}U_{-i}$ be a compact invariant set such that $P_g\subset X$.
By Lemma \ref{l-inv-X}, $\hat X$ is also invariant.
In particular, for every $x\in\hat X$ its grand orbit
$$GO(x)=\{z: g^m(z)=g^n(x)\mbox{ for some } m,n\ge 0 \}$$
is well-defined.

\begin{prop}\label{p-inv}
%Let $g: U'\to U$ be a BI map and $X\subset\cap_{i\ge 0}U_{-i}$ be a compact invariant set such that $P_g\subset X$.
Let
$$K=\{x\in\hat X: GO(x)\subset \hat X\}$$
and
$$D_\infty=U\setminus \hat X, \ \ D_*=U\setminus K.$$
Then:
\begin{enumerate}
\item $g^{-1}(D_\infty)\subset D_\infty$,
\item $\hat X\subset \cap_{i\ge 0}U_{-i}$,
%where $\hat X$ is the topological hull of $X$,
and $g(\hat X)\subset \hat X$,
\item $K$ is the maximal completely invariant full compact (perhaps, empty) which is contained in $\hat X$;
$g^{-1}(D_*)\subset D_*$ and $D_*$ is connected.
\end{enumerate}
%Moreover, assuming $X_*\neq\emptyset$, either $P_g\subset X_*$ and $X_*$ is the filled Julia set of a PL restriction, or $X_*$ is a proper subset of $P_g$.
\end{prop}

\begin{proof}[Proof of Proposition \ref{p-inv}]

Items (1)-(2) follow from Lemma \ref{l-inv-X} applied to the maps $g:U_{-i-1}\to U_{-i}$, $i=0,1,...$.

{\it Claim 1.} $g^{-1}(K)=K$ and $g^{-1}(D_*)\subset D_*$.

Proof. The equality follows directly from the definition of $K$, and the inclusion is a direct consequence of it.
%As $g^{-1}(D_\infty)\subset D_\infty$, the first inclusion follows from the definition of $D_*$.
%Now, since $g^{-1}(D_*)\subset D_*$, then
%The first claim about the inclusion follows directly from the second claim about the equality, so it's enough to prove the latter.
%First, the inclusion
%$g(K)\subset K$ follows directly from the definition of $K$.
%Let now $x\in K$ and $g(y)=x$. If $y\in D_*$, then either $y\in D_\infty$ and then $x\in X_{esc}\subset D_*$ by definition, a contradiction,
%or $g^k(y)\in X_{esc}$ for some $k\ge 0$. If $y\in X_{esc}$, then $x=g(y)\in X_{esc}\subset D_*$, a contradiction, and the remained case is that
%$g^i(x)\in X_{esc}$ for some $i\ge 0$, then $x\in BO(g^i(x))\subset D_*$, a contradiction, which proves Claim 1.

{\it Claim 2.} $K$ is a full compact, i.e., $K=\hat K$.

Proof. First, let $x\in\partial \hat K=\partial D_{*,\infty}$, where $D_{*,\infty}$ is the unbounded component of the complement to $K$, and $g(y)=x$. Note that $\partial U_{-i}\subset D_{*,\infty}$ for all $i$.
By Claim 1, $y\in K\subset \hat K$.
%If $y\in \Omega_*$, then $BO(y)\cap D_\infty\neq\emptyset$, hence, $x\notin K$, a contradiction.
If $y\in Int(\hat K)$, then we arrive at a contradiction similar to the proof of Lemma \ref{l-inv-X}(1);
as $x\in\partial D_{*,\infty}$, where $D_{*,\infty}$ is a connected open set containing $\partial U_0$, we can choose a nearby to $x$ point $x'\in D_{*,\infty}$ and joint $x'$ by a simple curve $\gamma$ to $\partial U_0$ inside of $D_{*,\infty}$ such that $\gamma$ avoids the critical values %$g(c)$
of $g$; then
there exist $y'\in g^{-1}(x')$ close to $y$, i.e. $y'\in Int(\hat K)$, and a simple curve $\gamma'$ (a component of $g^{-1}(\gamma)$) joining $y'$ and $\partial U_{-1}\subset D_{*,\infty}$;
hence, $\gamma'$ must cross $\partial \hat K$ at some $z'$ and then $g(z')\in \hat K\cap \gamma$, a contradiction.
We have shown that
\begin{equation}\label{eq-xstarinv}
g^{-1}(\partial\hat K)\subset \partial\hat K.
\end{equation}
Now, fix any $x\in W$, where $W$ is component of $Int(\hat K)$, and let $g^n(y)=x$, for some $n>0$. By (\ref{eq-xstarinv}),
$g^{-n}(\partial W)\subset \partial \hat K$, hence $y\in W'$, where $W'$ is also a component of $Int(\hat K)$.
Thus, $BO(x)\subset Int(\hat X)$. On the other hand,
%Proposition \ref{p-inv-X}(2) along with (\ref{eq-xstarinv}) imply that
let $x_m:=g^m(x)$, for some $m>0$. If $x_m\in\partial \hat K$, then $x\in\partial \hat K$, a contradiction.
If $x_m\notin \hat K$, i.e. $x_m\in D_{*,\infty}$, then we arrive at a contradiction similar to the proof of (\ref{eq-xstarinv}):
joint $x_m\in D_{*,\infty}$ by a simple curve $\gamma_m$ to $\partial U_0$ inside of $D_{*,\infty}$ such that $\gamma_m$ avoids the critical values
%$g(c),...,g^m(c)$
of $g^m$; then
$x\in Int(\hat K)\cap g^{-1}(x_m)$ is joined to $\partial U_{-m}$ by a simple curve $\gamma_0$ (a component of $g^{-m}(\gamma_m)$);
hence, $\gamma_0$ must cross $\partial \hat K$ at some $z_0$ and then $z_m:=g^m(z_0)\in g^m(\partial\hat K)\subset g^m(K)\subset \hat K$ and $z_m\in \gamma_m$, a contradiction since $\gamma_m$ and $\hat K$ are disjoint.

Thus we have just proved that:
\begin{equation}\label{eq-int-xstar}
\forall x\in Int(\hat K):
%GO(x)\mbox{ is well-defined and }
GO(x)\subset Int(\hat K).
\end{equation}
As $D_\infty\cap \hat X=\emptyset$ while $\hat K\subset \hat X$, (\ref{eq-int-xstar}) implies, by the definition of $K$, that
$Int(\hat K)\subset K$. This ends the proof of Claim 2.

Finally, by Claim 2, $D_*$ is a connected open set.
\end{proof}

\subsection{An auxiliary proposition}
\begin{prop}\label{l-backtocycle}
Let $g: U'\to U$ be a BI map.
Suppose that, for a Jordan curve $\Gamma_0$ in $U_0$ that encloses $P_g$, the alternative (A) of Proposition \ref{p-bi} holds. Let $\Omega$ be the unbounded component of $\C\setminus P_g$.
There exists a point $a\in \Gamma_0$ as follows.
Let $z\in U_0\cap \Omega$. Then, for some neighborhood $W\subset U_0\cap\Omega$ of $z$ and some sequence of univalent in $W$ branches $\psi_{n_i}$ of $g_0^{-n_i}$,
$\psi_{n_i}\to a$ uniformly in $W$.
\end{prop}
\begin{proof} Note $\Omega\cap U_0$ is connected as $\partial U_0\subset\Omega$.
By Proposition \ref{p-bi} (A),
there exist a point $a\in \Gamma_0$ and sequences $n_i\to\infty$ and $a_i\to a$ such that
$a_i\in U_{-n_i}$, $g^{n_i}(a_i)=a_i$ and, for each $i$, $|\lambda_i|>1$ where $\lambda_i=(g^{n_i})'(a_i)$.
Then $\lambda_i\to\infty$, as a part of the proof of Proposition \ref{p-bi}.
As $a\in\Omega\cap U_0$ and $\Omega\cap U_0$ is a connected open set, given $z\in U_0\cap\Omega$, there exists a simply-connected domain $E\subset\Omega\cap U_0$
which contains both $a,z$. On the other hand,
for every $i$ there exists a branch $\psi_{n_i}$ of $g_0^{-n_i}$ which is defined (hence, univalent) in some
neighborhood of $a_i$ such that $\psi(a_i)=a_i$ and $\psi_i'(a_i)=\lambda_i^{-1}\to 0$. Then $\psi_i$ can be extended to a univalent function to $W$
and, by the normality, $\psi_i\to a$ uniformly on compacts in $E$.
\end{proof}

\section{Proof of Theorem \ref{thm-hol-lf}}
The following lemma will be used throughout the proof:
\begin{lemma}\label{l-loc-inv-lf}
Let $f: V_\alpha\to V_\beta$ be a holomorphic map between neighborhoods of points $\alpha$, $\beta$ respectively, where $\beta=f(\alpha)$,
let $\Psi_\alpha, \Psi_\beta$ be holomorphic/meromorphic functions in $V_\alpha$, $V_\beta$ with the only possible zero/pole at $\alpha$, $\beta$
respectively, such that
$$\frac{|\Psi_\alpha|}{\Psi_\alpha}=\frac{\overline{f'}}{f'}\frac{|\Psi_\beta\circ f|}{\Psi_\beta\circ f} \mbox{ in } V_\alpha^*=V_\alpha\setminus \{\alpha\}.$$
Then:
\begin{enumerate}
\item[(a)] there exists $\kappa>0$ such that
\begin{equation}\label{eq-ka}
\Psi_\beta(f(z))f'(z)^2=\kappa \Psi_\alpha(z), \ \ z\in V_\alpha^*,
\end{equation}
\item[(b)] assume that $\Psi_\alpha$, $\Psi_\beta$ are holomorphic (in $V_\alpha, V_\beta$ resp.).
% in $B(a,r)$, $B(b,R)$ resp.
If
$\Psi_\alpha(\alpha)=0$ and
$\Psi_\beta(\beta)\neq 0$, then $f'(\alpha)=0$ and $\Psi_\alpha$ has zero at $\alpha$ of an even order, more precisely,
if $f'(z)\sim A(z-\alpha)^\ell$ as $z\to \alpha$ where $A\neq 0$, $\ell\in\N$, then
$\Psi_\alpha(z)\sim A^2\Psi_\beta(\beta)\kappa^{-1}(z-\alpha)^{2\ell}$ as $z\to \alpha$,
\item[(c)] assume that $f'(\alpha)=0$, $\Psi_\alpha$ is holomorphic in $V_\alpha$ and $\Psi_\alpha(\alpha)\neq 0$; then
$f''(a)\neq 0$ and $\Psi_\beta$ has a simple pole at $\beta$,
\item[(d)] assume that $\alpha=\beta$, i.e., $f(\alpha)=\alpha$ and (one can assume that) $\Psi_\beta=\Psi_\alpha$;

\begin{enumerate}
\item[(d1)] if $\lambda:=f'(\alpha)$ is such that $|\lambda|\neq 0, 1$, moreover, $\Psi_\alpha$ is holomorphic
%in $B(a,r)$
and $\Psi_\alpha(\alpha)\neq 0$, then
$\lambda^2=\kappa>0$ and $\Psi_\alpha=(S')^2$, where $S$ is the Konigs linearization function of $f$ at $\alpha$, that is:
$S$ is defined and univalent in a neighborhood of $\alpha$, $S(\alpha)=0$ and
$$S\circ f=\lambda S,$$
\item[(d2)] if $f'(\alpha)=0$, then $\Psi_\alpha$ has a double pole at $\alpha$.
\end{enumerate}

\end{enumerate}

\end{lemma}

\begin{proof}
(a) Function $F=\frac{(f')^2 \Psi_\beta\circ f}{\Psi_\alpha}$ is holomorphic and has no zeros in $V_\alpha^*$, and
$|F|/F\equiv 1$ in $V_a^*$. The claim follows.
(b) follows immediately from (\ref{eq-ka}).
(c) As $x\to \alpha$, we have: $z=f(x)\sim \beta+K_1(x-\alpha)^{\ell+1}$ for some $\ell\in\N$ and $K_1\neq 0$, and
$f'(x)\sim K_2(x-\alpha)^\ell$ for some $K_2\neq 0$. Hence, for $z=f(x)\to \beta$, as $x\to \alpha$, one can write:
$$\Psi_\beta(z)\sim \frac{\kappa\Psi_\alpha(\alpha)}{K_2^2 (x-\alpha)^{2\ell}}\sim
\frac{\kappa\Psi_\alpha(\alpha)}{K_3(z-\beta)^{\frac{2\ell}{\ell+1}}},$$
for some $K_3\neq 0$. As $\Psi$ is holomorphic in a punctured neighborhood of $\beta$, $2\ell/(\ell+1)$ must be an integer, hence, $\ell=1$
and $\Psi$ has a simple pole at $\beta$.
(d1) Let $\tilde\Psi=\Psi\circ S^{-1} [(S^{-1})']^2$. Then the equation (\ref{eq-ka}) turns into the following:
$\lambda^2\tilde\Psi(\lambda w)=\kappa\tilde\Psi(w)$, where $\tilde\Psi$ is holomorphic near $0$ and $\tilde\Psi(0)\neq 0$.
Expanding $\tilde\Psi$ in a power series near $0$, the claim follows.
(d2) Let $m\ge 2$ be such that $f(z)-\alpha\sim K_4(z-\alpha)^m$ for some $K_4\neq 0$. Then there exists the Bottcher holomorphic
change of coordinate $B$ near $\alpha$, $B(\alpha)=0$ such that $B\circ f\circ B^{-1}(w)=w^m$. Let $\tilde\Psi=\Psi\circ B^{-1} [(B^{-1})']^2$. Then the equation (\ref{eq-ka}) turns into the following:
$ [(w^m)']^2\tilde\Psi(w^m)=\kappa\tilde\Psi(w)$. If $c_{-\ell}/w^\ell$, $\ell>0$, be the first non-zero coefficient in the Laurant expansion of $\tilde\Psi$ near $0$, then the equation implies that $m\ell-2m+2=\ell$, i.e., $\ell=2$.
%Iterating the equation we get similarly that all other coefficients vanish.

%Left to the reader.
\end{proof}

Recall that $X\subset\cap_{i\ge 0} U_{-i}$ is a compact set such that
%$K\subset X\subset\cap_{i\ge 0} U_{-i}$ are two full compact subsets of every $U_{-i}$, such that
$P_g\subset X$ and $g(X)\subset X$, i.e., $X$ is (forward) invariant.
As $U_{-i}$ is simply connected, $X\subset U_{-i}$ implies $\hat X\subset U_{-i}$. Hence, $\hat X\subset\cap_{i\ge 0} U_{-i}$.
%Hence, the complements
%$$D_\infty=\cup_{i=0}^\infty U_{-i}\setminus \hat X$$
%is an open connected set.
By Lemma \ref{l-inv-X}, $\hat X$ is forward invariant too.
%In particular, for every $x\in\hat X$ its grand orbit
%$$GO(x)=\{z: g^m(z)=g^n(x)\mbox{ for some } m,n\ge 0 \}$$
%is well-defined.
As in Proposition \ref{p-inv}, let
$$K=\{x\in \hat X: GO(x)\subset \hat X\}.$$
%i.e., is the maximal completely invariant subset of $\hat X$.
In case $K\neq\emptyset$, by Proposition \ref{p-inv}, $K$ is a full compact (i.e., $\hat K=K$).
% which is completely invariant, i.e., $g^{-1}(K)=K$.
%while $X_*$ is either empty or a non-empty
%By Proposition \ref{p-inv},
%Then $\hat X$ is (forward) invariant while $K$ is either empty or a completely invariant full compact.
Let
$$D_\infty=\cup_{i=0}^\infty U_{-i}\setminus \hat X, \ \ D_{*}=\cup_{i=0}^\infty U_{-i}\setminus K.$$
%a connected open set.
%Then $\hat X$ is (forward) invariant, $K$ is either empty or a completely invariant full compact,
Then $D_\infty$, $D_*$
are non-empty open connected sets,
$D_\infty\subset D_*$ and each of them is backward invariant, i.e., $g^{-1}(D_\infty)\subset D_\infty$ and $g^{-1}(D_*)\subset D_*$.
%Assume that there is a holomorphic/meromorphic line field
%$\Lambda_*$ on $D_*$ as follows:
%$\Lambda_*$ is $g$-invariant, i.e.,
%$(\overline{g'(z)}/g'(z)) \Lambda_*(g(z))=\Lambda_*(z)$ for every $z\in g^{-1}(D_*)$ other than a pole of $\Lambda_*$, and
%$\Lambda_*$ is holomorphic locally univalent in $D_\infty$.

%Recall that, by Proposition \ref{p-inv},
%$\hat X$ is (forward) invariant, $K$ is either empty or a completely invariant full compact, hence,
%$D_\infty$, $D_*$ are open connected, $D_\infty\subset D_*$ and each of them is backward invariant.

$\Lambda$ is a locally univalent line field on $D_\infty$ which is $g$-invariant,i.e.,
$(\overline{g'(z)}/g'(z)) \Lambda(g(z))=\Lambda(z)$, for every $z\in g^{-1}(D_\infty)$.
Moreover, $\Lambda$ is fully $g$-invariant, i.e.,
whenever $z=g^n(y_1)=g^m(y_2)$, for some $z\in \hat X\setminus K$, $n,m\ge 0$ and $y_1,y_2\in D_\infty$ and such that, for some $i\ge 0$
and some neighborhood $W\subset D_\infty$ of $y_1$,
a local branch $F=g_i^{-m}\circ g^n$ is well-defined and univalent on $W$ and $F(W)\subset D_\infty$, then
$$F^*\Lambda=\Lambda.$$

First, we prove that $\Lambda$ extends from $D_\infty$ to a holomorphic/meromorphic invariant line field $\Lambda_*$ on $D_*$.
Introduce some notations. Let $z=g^n(y_1)=g^m(y_2)$.
%, for some $y, z\notin K$, $n,m\ge 0$ and $y_1,y_2\in D_\infty$.
Choose small enough neighborhoods $W_1$ of $y_1$, $W_2$ of $y_2$ and $W$ of $z$ such that $g^n:W_1\to W$, $g^m:W_2\to W$ are covering maps
of degrees $l_1, l_2\ge 1$ where $l_1$ is the degree of $g^n$ at $l_1$, and similar for $l_2$. Let
$$F_{m,n}=g^{-m}\circ g^n: W_1\to W_2$$
be the corresponding (possibly, many-valued) map. It has a singularity at $y_1$ of the form $(z-y_1)^t$ where $t=l_1/l_2$.

In the next steps (1)-(4) we define an extension $\Lambda_*$ of $\Lambda$. Let $z_0\in \hat X\setminus K$. By the definition of $K$ it means that
there exists $y_0\in GO(z_0)\cap D_\infty$, i.e.,
\begin{equation}\label{e-lambdarel}
w_0:=g^n(z_0)=g^m(y_0), \mbox{ for some } m,n\ge 0, y_0\in D_\infty.
\end{equation}
Let $l_z$ be the degree of $g^n$ at $z_0$
and $l_y$ be the degree of $g^m$ at $y_0$.

(1) $l:=l_y=1$.  Then $F_{m,n}=g^{-m}\circ g^n$ is a local holomorphic map such that $F_{m,n}(z_0)=y_0$. Define
$$\Lambda_*:=F_{m,n}^*(\Lambda)=\Lambda\circ F_{m,n} (|F_{m,n}'|/F_{m,n}')^2,$$
which is a holomorphic line field near $z_0$.

(2) $l:=l_y>1$, that is, $g^m:B'\to B$ is a covering map of degree $l>1$ with a single critical point at
$y_1$ where $B\subset \hat X\setminus K$ is a small disk centered at $w_0$ and $B'\subset D_\infty$ is a simply connected neighborhood of $y_0$.

We begin by noticing that as $B'$ is a simply connected domain where $\Lambda$ is a locally univalent line field, there exists a holomorphic locally injective function $\phi$ in $B'$ such that
$\Lambda=|\phi|/\phi$ in $B'$. Now, choose some $b\in B\setminus \{w_0\}$
%such that $\Lambda_D$ is locally univalent near $b$ and
and let $a_1,...,a_l$ be all $l$ pairwise different preimages of $b$ under the map $g^m: B'\to B$.  Let $B_0\subset B\setminus \{w_0\}$ be a small enough disk centered at $b$, and let $h_{B_0, i}$, $i=1,...,l$, be all homeomorphic branches
of $g^{-m}: B_0\to B'$. Denote $B_{0,i}=h_{B_0, i}(B_0)$.
%As $B_{0,i}$, $i=1,...,l$, are all contained in $B'$ where $\Lambda_D$ is well-defined
%and univalent, by Lemma \ref{l-loc-inv-lf}, part (a), for every $i=1,...,l$ there exists a holomorphic locally injective in $B_0$ function $\psi_{b,i}$ such that
%there exist functions $\psi_b$, $\psi_{a_i}$, which are holomorphic in $B_0$, $B_{0,i}$, $i=1,...,m$, respectively, such that
%$\Lambda_D=|\psi_{b,i}|/\psi_{b,i}$ in $B_0$,
%$\Lambda=|\psi_{a_i}|/\psi_{a_i}$, in their domains of definitions and such that,
For each $i=1,...,l$, let
\begin{equation}\label{eq-aii}
\psi_{b,i}(z)=h_{B_0,i}'(z)^2\phi(h_{B_0,i}(z)). \ \ z\in B_0.
\end{equation}
Observe that, for each $i=2,...,l$, the map $h_{B_0,i}\circ g^m: B_{0,1}\to B_{0,i}$ preserves the line field $\Lambda$.
This implies that
%On the other hand, as $\Lambda_D=|\psi_{b,i}|/\psi_{b,i}$ on $B_0$,
for each $i=1,...,l$ there exists $\lambda_i>0$, $i=1,...,l$, $\lambda_1=1$,
such that $\psi_{b,i}=\lambda_i\psi_{b,1}$. Let $\lambda:=\lambda_1+...+\lambda_m>0$ and
$\psi_b:=\lambda\psi_{b,1}$.
%Then $\Lambda_D=|\psi_{b}|/\psi_{b}$ while
Summing up the equations (\ref{eq-aii}) we get:
\begin{equation}\label{eq-sum}
\psi_b=\sum_{i=1}^l h_{B_0,i}'(z)^2\phi(h_{B_0,i}(z)), \ \ z\in B_0.
\end{equation}
Let us consider the right-hand side of (\ref{eq-sum}):
\begin{equation}\label{eq-h}
H(z)=\sum_{i=1}^l h_{B_0,i}'(z)^2\phi(h_{B_0,i}(z))=\sum_{u\in B': g^m(u)=z}\frac{\phi(u)}{(g^m)'(u)^2}, \ \ z\in B_0.
\end{equation}
As $\phi$ is holomorphic in $B'$ and $h_{B_0,i}: B_0\to B'$ are all local inverse branches of $g^m: B'\to B$,
it is easy to see that $H=\lambda\psi_{b,1}$ extends from $B_0$ to a well-defined holomorphic/meromorphic function in $B$
with the only possible pole at $w_0$.
This allows us to define a holo/mero line field in $B$ as
$\Lambda_*=\frac{|H|}{H}$.
As $\lambda\phi=[(g^m)']^2 H\circ g^m$
then $(g^m)^*(\Lambda_*)=\Lambda$ in a neighborhood of $y_0$.
Then we spread $\Lambda_*$ backward along segments of orbits from $w_0$ to $y_0$ and to $z_0$ as follows: $\Lambda_*=(g^{m-i})^*(\Lambda_*)$ in a neighborhood of each point $g^i(y_0)$, $i=i_0,i_0+1,...,m-1$,
where $i_0>0$ is minimal such that $g^i(y_0)\in\hat X$, and $\Lambda_*=(g^{n-j})^*(\Lambda_*)$ in a neighborhood of each point $g^j(z_0)$, $j=0,1,...,n-1$.
Then $\Lambda$ extended by $\Lambda_*$ in neighborhoods of points $g^i(y_0)$, $i=i_0,...,m$, and $g^j(z_0)$, $j=0,...,n$,
is a $g$-invariant holomorphic/meromorphic line field defined near segments of orbit
$y_0,g(y_0),...,g^m(y_0)=w_0$ and $z_0,g(z_0),...,g^n(z_0)=w_0$. We see that
$$\Lambda_*=F_{m,n}^*(\Lambda),$$
in a punctured neighborhood of $z_0$, for any local branch of possible multi-valued map $F_{m,n}$.

(3) Let us show that a holomorphic/meromorphic line field $\Lambda_*$ near the point $z_0\in\hat X\setminus K$ which is built in (1)-(2)
is defined correctly.
Namely, let, along with the relation (\ref{e-lambdarel}) for $z_0$, there exists another one:
%there exists $y_0\in GO(z_0)\cap D_\infty$, i.e.,
%\begin{equation}\label{e-lambdaext}
$w_1:=g^{n_1}(z_0)=g^{m_1}(y_1)$ for some $m_1,n_1\ge 0$ and $y_1\in D_\infty$.
W.l.o.g. we assume that $n_1\ge n$.

Let $\Lambda_*^1$ be the corresponding holo/merom line field near $z_0$ built by the latter relation.
%\end{equation}
%Let $l_z$ be the degree of $g^n$ at $z_0$
%and $l_y$ be the degree of $g^m$ at $y_0$.
To show that $\Lambda_*=\Lambda_*^1$ near $z_0$ it is enough to check this in a neighborhood $W$ of some other point $z_1$ which is close enough to $z_0$. Choose $z_1$ such that both maps $F_{m,n}$, $F_{m_1,n_1}$ which send $y_0$ to $z_0$ and $y_1$ to $z_0$, respectively, are local
homeomorphisms in $W$. Let $\tilde y=F_{m,n}(z_1)$, $\tilde y_1=F_{m_1,n_1}(z_1)$.
Then we have, near $z_1$ and for $\Lambda$ near $\tilde y$ and $\tilde y_1$, respectively:
$$\Lambda_*=F_{m,n}^*(\Lambda), \ \ \Lambda_*^1=F_{m,n}^*(\Lambda).$$
On the other hand, since $\Lambda$ is invariant by the full dynamics,
$$(F_{m_1,n_1}\circ F_{m,n}^{-1})^*(\Lambda)=(g^{-m_1}\circ g^{n_1-n}\circ g^m)^*(\Lambda)=\Lambda.$$
This yields that $\Lambda_*=\Lambda_*^1$ in a neighborhood of $z_1$ which is arbitrary close to $z$. Since $\Lambda_*$, $\Lambda_*^1$ are both
holo/mero in a neighborhood of $z_0$, then they are equal.

(4) $g$-invariance of the obtained line field $\Lambda_*$ follows by the construction.

%???????????????????????????????????????????????????????????????????????????????/

We proceed with the alternative (PL)-(Ch).
Let $O(z)=\{g^n(z): n=0,1,2,...\}$ denote the forward orbit of $z\in\cap_{n\ge 0}U_{-n}$.

{\bf Case $K\neq\emptyset$.} Our primary goal is to prove that $C_g\subset K$. Then Theorem \ref{thm-m} would immediately imply
the existence of a PL restriction around $P_g$.
So assume the contrary: $C'_g:=C_g\setminus K\neq\emptyset$.

\iffalse

(II). First, by Proposition \ref{p-bi}, the alternative (A) must hold, where the Jordan curve $\Gamma_0$ is chosen so that it surrounds the full compact $\hat X$:
there exist a point $a\in \Gamma_0$ and sequences $n_i\to\infty$ and $a_i\to a$ such that
$a_i\in U_{-n_i}$, $g^{n_i}(a_i)=a_i$ and, for each $i$, $|\lambda_i|>1$ where $\lambda_i=(g^{n_i})'(a_i)$.
For every $i$, as $a_i\in U_0\cap U_{-n_i}$ and $|\lambda_i|>1$, there exists a branch $\psi_{n_i}$ of $g_0^{-n_i}$ which is defined (hence, univalent) in some
neighborhood of $a_i$ such that $\psi(a_i)=a_i$.
As $a\notin P_g$, there exists a disk $Z:=B(a, r)\subset U_0$ such that $\overline{Z}\subset U_0\setminus P_g$.
Therefore, each $\psi_i$ extends to a univalent map to $Z$. Moreover, as it is shown in the course of the proof of the alternative (A) of Proposition 3.2, $\lambda_i\to\infty$.
Equivalently, $\psi_i'(a_i)=\lambda_i^{-1}\to 0$. In turn, shrinking the radius $r$ of the disk $Z$ if necessary, this implies that $a_i\in\psi_{n_i}(Z)\subset\overline{\psi_{n_i}(Z)}\subset Z$ for all $i$ big enough.

\fi

\begin{lemma}\label{l-zero-even}
There exists $c_*\in C'_g$ such that $c_*$ is a zero of $\Lambda_*$ of an even order.
\end{lemma}
\begin{proof}
It follows from Theorem \ref{thm-m-compl} that the set
$$C'_\infty:=\{c\in C'_g: O(c) \mbox{ infinite }\}\neq\emptyset.$$
%In turn, this implies that

%(*) {\it there exists a point $z_0$ such that $g(z_0)\in \cup_{c\in C'_\infty} O(g(c)))$ but $z_0\notin \cup_{c\in C'_g} O(c)$.}
%$$g^{-1}(\cup_{c\in C'_g} O(g(c)))\setminus \cup_{c\in C'_g} O(c)\neq\emptyset.$z

\iffalse
----------------------

WRONG: As $K$ is completely invariant, $w_0\notin K$, then, by the definition of $K$, $w_0=g^m(w_1)$, for some $m\ge 0$, $w_1\in D_\infty$.
Hence, $\Lambda_*$ is locally univalent at $w_1$. By (*) and the $g$-invariance of $\Lambda_*$, then $\Lambda_*$ is locally univalent at $z_0=g(w_0)$ where
$z_0=g^n(c)$ for some $c\in C'_g$ and $n\ge 1$ where $g^j(c)\notin C'_g$, for $j=1,...,m$. Then, by ????, $c$ is a zero of $\Lambda_*$ of an even order.

------------------------

\fi

Let $\omega'_\infty=\cup_{c\in C'_\infty}\omega(c)$ where $\omega(z)$ is the set of limit points of $O(z)$. There are two cases to consider.

{\it (a) $\omega'_\infty\subset\partial K$.} Let $\Omega$ be the unbounded component of $\C\setminus P_g$ and
$\Omega':=\C\setminus \{K\cup \cup_{c\in C'_g} O(g(c))\}$. As $\omega'_\infty\subset\partial K$ then $\Omega'\subset\Omega$, moreover,
$\Omega'$ is open and connected because $K$ is full and the set $\cup_{i\ge 1}g^i(C'_g)\}$ is discreet.
%Then the unbounded component $\Omega$ of $\C\setminus P_g$ contains the following open subset
%$\Omega':=\C\setminus \{K\cup \cup_{c\in C'_g} O(c)\}$, which is also connected because $K$ is full and the set $\cup_{i\ge 1}g^i(C'_g)\}$ is discreet.
Since $C'_\infty\neq\emptyset$, there exists a point $z_0$ such that $g(z_0)\in \cup_{c\in C'_\infty} O(g(c)))$ but $z_0\notin \cup_{c\in C'_g} O(c)$.
%Let $z_0$ be as in (*).
Then $z_0\in\Omega'\subset\Omega$. Apply Proposition \ref{l-backtocycle} to $z_0$ and a Jordan curve $\Gamma_0$ in $U_0$ which encloses the full compact $\hat X\supset P_g$, and
find a sequence $\psi_i$ of branches of $g_0^{-n_i}$ in a neighborhood $W$ of $z_0$ such that $\psi_i\to \Gamma_0$ uniformly in $W$. As $\Lambda_*$ is locally univalent
in $U_0\setminus \hat X$, by the invariance, $\Lambda_*$ is locally univalent at $z_0$, hence, also at $w_0:=g(z_0)\in \cup_{c\in C'_g} O(g(c)))$,
where
$w_0=g^n(c_*)$ for some $c_*\in C'_g$ and $n\ge 1$ such that $g^j(c_*)\notin C'_g$, for $j=1,...,m$. Then
$\kappa^n \phi_{c_*}(z)=(g^n)(z)^2\phi_{w_0}(g^n(z))$ for all $z$ near $c_*$. Therefore,
$c_*$ is a zero of $\Lambda_*$ of an even order.
(See also Lemma \ref{l-loc-inv-lf}(a)-(b).)

{\it (b) $\omega'_\infty\setminus K\neq\emptyset$.} Equivalently, there exist $c\in C'_\infty$, $k_i\to\infty$, $b\in U_0\setminus K$ such that $c_k:=g^k(c)\notin C'_g$ for all $k=1,2,...$, all $c_k$ are pairwise different,
and $c_{k_i}\to b$. As $c\in \hat X\setminus K$, there exist minimal $m\ge 0$, $n>0$ and $y\in U_0\setminus \hat X$ such that $g^m(y)=g^n(c)$. Note that $\Lambda_*$ is locally univalent at $y$.
Consider two subcases. If $q:=g^j(y)\in C'_g$, for some minimal $0<j\le m$, then $\Lambda_*$ is locally univalent at $q$, therefore, $\Lambda_*$ would have poles at any $g^i(q)$, $i>j$. In particular,
$\Lambda_*$ has a pole at any point $c_{k_i}$. But then $\Lambda_*$ would have a limit points $b\notin K$ for its poles, a contradiction as $\Lambda_*$ is meromorphic off $K$.
The reminder subcase is that $g^i(y)\notin C'_g$, for all $0<i\le m$. Then $\Lambda_*$ is locally univalent at $g^m(y)=g^n(c)$. Then we end the proof as in Case (a) concluding that $c_*:=c$ is a zero of $\Lambda_*$
of an even order.

\end{proof}

Let $N=N_0\cup N_\infty$, where $N_0$, $N_\infty$ be the set of zeroes and poles of $\Lambda_*$ respectively. Note that $N\cap D_\infty=\emptyset$
and $N$ is a discreet set in $D_*$. In other words, all possible limit points of the set $N$ are in $\partial K$.

\begin{lemma}\label{l-anaext}
Let $z_0\in D_*$ and $\phi$ be a univalent function defined in a ball $B\subset \Omega$ centered at $z_0$ such that $\Lambda_*=|(\phi')^2|/(\phi')^2$ in $B$. Let $\gamma: [0,1]\to D_*$ be a curve such that $\gamma(0)=z_0$, $\gamma(t)\notin N$ for $0\le t<1$ and $\gamma(1)=c_*$.
Then $\phi$ has an analytic continuation
%$\phi_\gamma: [0,1]\to\C$
along $\gamma$ such that the result $\phi_1$ of the analytic continuation at $t=1$ is a locally holomorphic function near $c_*$ such that $\phi_1'(c_*)=0$.
%such that $\phi_\gamma(t)$ extends to a locally univalent function for $0\le t<1$ while
\end{lemma}

\begin{proof} As the set $N$ is discreet, there exists a neighborhood $\Omega\subset D_*$ of $\gamma$ such that $\Omega\cap N=\{c_*\}$.
The function $\Phi=(\phi')^2$ admits an analytic continuation along $\gamma$.
Indeed, let $\Phi_t$ be the result of an analytic continuation of $(\Phi, B)$ along $\gamma$ to a ball $B_t\subset \Omega$ centered at
$z_t=\gamma(t)$, for some $0<t<1$, and let $B_{\tilde t}\subset \Omega$ be a ball centered at $\tilde z=\gamma(\tilde t)$, $t<\tilde t\le 1$, such that
$\gamma([t,\tilde t])\subset B_t\cup B_{\tilde t}$. As $V:=B\cup B_{\tilde t}$ is a simply connected subdomain of $\Omega$, there exists a holomorphic function
$\Psi$ in $V$ such that $\Lambda_*=|\Psi|/\Psi$ in $V$. Therefore, $\tilde\Phi=\kappa\Psi$ in $B_{\tilde t}$, for some $\kappa>0$,
so that $\kappa\Psi$ is an analytic continuation of $\Phi_t$ from $B_t$ to $B_{\tilde t}$.

Secondly, by the choice of $\Omega$, $\Phi_t$ has no zero in $B_{\tilde t}$ unless $t=1$ in which case $\gamma(1)=c_*$ is a zero of $\Phi_1$ of an even order. This implies that one can choose local branches of $(\Phi_t)^{1/2}$ recursively
in such a way that
$\phi'$ would have an analytic continuation along $\gamma$. Therefore, $\phi$ extends analytically along $\gamma$ as well, moreover,
$\phi_1'(c_*)=0$.

\end{proof}

Choose a Jordan curve $\Gamma_0$ such that it surrounds the full compact $\hat X$ and apply Proposition \ref{p-bi}.
Then the alternative (A) of Proposition \ref{p-bi} must hold because otherwise, by the alternative (B), $C_g\subset K$, in contradiction with our assumption. Thus
there exist a point $a\in \Gamma_0$ and sequences $n_i\to\infty$ and $a_i\to a$ such that
$a_i\in U_{-n_i}$, $g^{n_i}(a_i)=a_i$ and, for each $i$, $|\lambda_i|>1$ where $\lambda_i=(g^{n_i})'(a_i)$.
For every $i$, as $a_i\in U_0\cap U_{-n_i}$ and $|\lambda_i|>1$, there exists a branch $\psi_{n_i}$ of $g_0^{-n_i}$ which is defined (hence, univalent) in some
neighborhood of $a_i$ such that $\psi(a_i)=a_i$.
As $a\notin P_g$, there exists a disk $Z:=B(a, r)\subset U_0$ such that $\overline{Z}\subset U_0\setminus P_g$.
Therefore, each $\psi_i$ extends to a univalent map to $Z$. Moreover, as it is shown in the course of the proof of the alternative (A) of Proposition 3.2, $\lambda_i\to\infty$.
Equivalently, $\psi_i'(a_i)=\lambda_i^{-1}\to 0$. In turn, shrinking the radius $r$ of the disk $Z$ if necessary, this implies that $a_i\in\psi_{n_i}(Z)\subset\overline{\psi_{n_i}(Z)}\subset Z$ for all $i$ big enough. By the invariance of $\Lambda_*$,
\begin{equation}\label{e-psi}
\Lambda_*\circ\psi_{n_i}(z)\frac{|\psi'_{n_i}(z)|^2}{\psi_{n_i}(z)^2}=\Lambda_* \mbox{ for all big enough } i \mbox{ and all } z\in Z.
\end{equation}
Fix any big $i$ and let $S_i$ be a Koenigs linearization function of $\psi_{n_i}$ at $a_i$, i.e., $S_i(a_{n_i})=0$, $S'_i(a_{n_i})\neq 0$ and
$$S_i\circ\psi_{n_i}=\lambda_i^{-1} S_i$$
near $a_{n_i}$.

As $\overline{\psi_{n_i}(Z)}\subset Z$,
$S_i$ extends to a univalent function in $Z$.
Since $\Lambda_*$ is locally univalent in
$Z$, $\Lambda_*=|\phi|/\phi$ for some holomorphic locally univalent function $\phi$ in $Z$.
For every big $i$, apply Lemma \ref{l-loc-inv-lf}(d) to $\alpha=a_i$ and $f=\psi_{n_i}$. Then $\phi=\kappa_i S_i^2$ for some $\kappa_i>0$.
Hence, $S_i'=\pm\alpha_i S'_{i_0}$ for some big $i_0$ and all $i>i_0$, where $\alpha_i=\sqrt{\kappa_{i_0}/\kappa_i}>0$.
As $S_i(a_{n_i})=0$ then $S_i=\pm\alpha_i(S_i-S_{i_0}(a_{n_i}))$.
As the Koenigs function is unique up to a multiplication to a non-zero factor,
after replacing each $S_i$, $i>i_0$, by $\pm(\alpha_i)^{-1} S_i$ and denoting
$$S=S_{i_0},$$
we get $S_i(z)=S(z)-S(a_{n_i})$ for all big $i$ and all $z\in Z$.

Let us take $z_0=a$ where $a\in\Gamma_0$ be as above. Find a curve $\gamma$ as in
Lemma \ref{l-anaext}, i.e., $\gamma: [0,1]\to D_*$ is such that $\gamma(0)=a$, $\gamma(t)\notin N$ for $0\le t<1$ and $\gamma(1)=c_*$.
More precisely, as $a, c_*$ lie in a connected domain $U_0\setminus K\subset D_*$, we choose $\gamma: [0,1]\to U_0\setminus K$
to be a simple curve.
%Therefore, there exists a simply-connected domain $\Omega\subset D_*$ such that $\gamma\subset\Omega$ and $\Omega\cap N=\{c_*\}$. Shrinking the ball $Z$, one can assume that $Z\subset\Omega$.
As $\Lambda_*=|S_i'|^2/S_i^2$ in $Z$ and $\gamma$, it follows from Lemma \ref{l-anaext} and its proof
that there exists a small simply-connected neighborhood $\Omega$ of $\gamma$ such that $\Omega\subset U_0\setminus K$, $\Omega\cap N=\{c_8\}$, and each $S_i$ extends to a holomorphic function in $\Omega$
such that $S_i'(z)=0$ iff $z=c_*$.
Replacing $\Omega$ by a slightly smaller one, one can assume that the image $S(\Omega)$ is a bounded set.
As $S_i=S-S(a_{n_i})$ in $Z$, hence, also in $\Omega$, where $S(a_{n_i})\to S(a)\in\C$, a sequence of images $\{S_i(\Omega)\}$ is uniformly bounded. Note that $0=S_i(a_{n_i})\in S_i(\Omega)$ and $S_i(Z)=S(Z)-S(a_{n_i})\to S(Z)-S(a)\ni S(a)-S(a)=0$. Therefore, as $\lambda_i^{-1}\to 0$, we can find and {\it fix} an index $k$ such that $\lambda_k^{-1}S_k(\Omega)\subset S_k(Z)$. On the other hand, recall that
\begin{equation}\label{e-sext}
\psi_{n_k}=S_k^{-1}\lambda_k^{-1} S_k \mbox{ on } Z.
\end{equation}
As $\lambda_k^{-1}S_k(\Omega)\subset S_k(Z)$ and $S_k$ is univalent on $Z$, then

(***) {\it $\psi_{n_k}$ extends by (\ref{e-sext}) to a well-defined holomorphic function on the whole domain $\Omega$.}

In turn, we recall that $\psi_{n_k}$ is a well-defined on $Z$ branch of a many-valued function
$g_0^{-n_k}=g_{n_k-1}^{-1}\circ...\circ g_{-1}^{-1}\circ g_0^{-1}$,
where $g_0^{-n_k}$ is a multi-valued inverse to a proper holomorphic map $g^{n_k}: U_{-n_k}\to U_0$.
Since $\psi_{n_k}=g_0^{-n_k}$ extends to a holomorphic map in $\Omega\subset U_0$, this leads to the conclusion that
$\psi_{n_i}$ must be univalent on $\Omega$. On the other hand, as $c_*\in \Omega$ and $S_k'(c_*)=0$, then
$\psi_{n_k}'(c_*)=\lambda_k^{-1}(S_k)'(\lambda_k^{-1}S_k(c_*))S_k'(c_*)=0$.
Since $\psi_{n_k}$ is univalent in $\Omega\ni c_*$, we arrived at a contradiction with the assumption that $C_g\setminus K\neq\emptyset$.

Thus $C_g\subset K$ where $K$ is completely invariant full compact inside of $\hat X\subset\cap_{i\ge 0}U_{-i}$. By Theorem \ref{thm-m}, there exists a PL restriction $g: g_0^{-1}(V)\to V$ around $P_g$ with the filled Julia set $K$ where $V\supset P_g$ is a topological disk.
Since $P_g\subset K$ and $\Lambda$ is locally univalent on $D_\infty$, it is easy to see that the extension $\Lambda_*$
of $\Lambda$ from $D_\infty$ to $D_*=U\setminus K$ is also holomorphic locally univalent.
%This finishes the proof that if $K\neq\emptyset$, the alternative (PL) must hold.

To finishes the proof that in the case $K\neq\emptyset$ the alternative (PL) must hold it remains to show that $K=\hat X$.
Let, $V_{i}=g_0^{-i}(V)$, $i=0,1,...$. Since $\cap_{i\ge 0}V_{i}=K$, it's enough to prove that $\hat X\subset V_i$ for every $i$.
To this end,
choose a Jordan domain $L$ such that $\hat X\subset L\subset \overline{L}\subset U_0$. Then, given $i>0$,
by Proposition \ref{p-compl},
there exists $N>0$ such that $\overline{g_0^{-N}(L)}\subset V_i$. On the other hand, $g^N: g_0^{-N}(L)\to L$ is a proper map while
$P_g\subset\hat X\subset L$. Therefore, since $\hat X$ is forward invariant, $\hat X\subset g_0^{-N}(\hat X)\subset g_0^{-N}(L)\subset V_i$.
We are done.

{\bf Case $K=\emptyset$.} Another words, $D_*=U$ and the extension $\Lambda_*$ is a meromorphic invariant line field with its support $U$.
Based on this, the rest of the proof of (Ch) follows essentially the one of Proposition 13.2 of \cite{box}, or can be derived from Lemma \ref{l-loc-inv-lf}.

\end{document}